\documentclass[preprint,11pt]{amsart}
\usepackage{geometry}
\usepackage[english]{babel}
\usepackage{amsmath, amssymb, amsthm}
\usepackage{amsfonts}
\usepackage[longend,ruled,linesnumbered]{algorithm2e}
\usepackage{fancyhdr}
\usepackage{array}
\usepackage{listings}
\usepackage{color}
\usepackage{graphicx}
\usepackage{booktabs}
\usepackage{amssymb, appendix, bm,hyperref, mathrsfs}
\newtheorem{theorem}{Theorem}[section]
\newtheorem{lemma}{Lemma}[section]
\newtheorem{corollary}{Corollary}[section]

\newtheorem{example}{Example}[section]
\newtheorem{definition}{Definition}[section]

\newtheorem{remark}{Remark}[section]

\numberwithin{equation}{section}

\newcommand{\Ric}{{\rm Ric}}

\newcommand{\KN}{\mathbin{\bigcirc\mspace{-15mu}\wedge\mspace{2.5mu}}}
\newcommand{ \di }{\text{div}}

\begin{document}


\title{Classification and rigidity of Harmonic-Ricci solitons \\ under Weyl tensor conditions }

\author[Qun Chen]{Qun Chen}
\address{School of Mathematics and Statistics, Wuhan University,
Wuhan 430072, China}
\email{qunchen@whu.edu.cn}

\author{Xuliang Luo$^{\ast}$}
\address{School of Mathematics and Statistics, Wuhan University, Wuhan 430072, China}
\email{xul.luo@whu.edu.cn}

\thanks{$^{\ast}$Corresponding author.}
\thanks{This work is partially supported by NNSFC
(Grant Nos. 12331002, 12531002).}
\maketitle

\section*{Abstract}
We prove a full classification of complete gradient shrinking harmonic-Ricci solitons with a semipositive Weyl-Ricci tensor. We also prove   rigidity results of gradient harmonic-Ricci solitons under vanishing conditions of the modified Weyl tensors.

\par\noindent\textbf{keywords} Harmonic-Ricci flow; Harmonic-Ricci solitons; Weyl tensor; classification; rigidity.


\section{Introduction}

Harmonic-Ricci flow was introduced by M$\ddot{\text{u}}$ller in \cite{muller2012ricci}
which is given by
\begin{equation}\label{1.0}
  \left\{
\begin{aligned}
\frac{\partial}{\partial t}g &=-2{\rm Ric}+2\alpha\nabla\varphi\otimes\nabla\varphi,\\
\frac{\partial}{\partial t}\varphi &=\tau_{g}(\varphi).
\end{aligned}
\right.
\end{equation}
where $\Ric$ denotes the Ricci curvature of the Riemannian manifold $(M,g)$, $\varphi: M\rightarrow N$ is a smooth  map between two Riemannian
manifolds, $\tau_{g}(\varphi)$ denotes the tension field of the map $\varphi$
with respect to the evolving metric $g$ and  $\alpha$ is a positive coupling constant.




Similar to the Ricci solitons, harmonic-Ricci solitons are self-similar solutions of the harmonic-Ricci flow, which are defined as follows:

\begin{definition}\label{RHS}
Let $(M^n,g)$ and $(N^m,h)$ be two Riemannian manifolds, $\varphi: M \rightarrow N$ a smooth map from $M$ to $N$, $\alpha$ a positive constant, $X$ a vector field and $\lambda\in \mathbb{R}$.
We say that $((M,g),(N,h),X,\varphi)$ is a harmonic-Ricci soliton with respect to $\alpha$ and $\lambda$ if it satisfies:

  \begin{equation}\label{1.1}
    \left\{
\begin{aligned}
&\Ric-\alpha \nabla\varphi\otimes\nabla\varphi+\frac{1}{2}\mathfrak{L}_Xg=\lambda g,\\
&\tau_{g}(\varphi)=d\varphi(X),
\end{aligned}
\right.
 \end{equation}
  where $\mathfrak{L}_Xg$ is the Lie derivative of the metric g in the direction $X$.  The harmonic-Ricci soliton is
  called $\mathbf{shrinking}$, $\mathbf{steady}$ or $\mathbf{expanding}$ if $\lambda>0,\lambda=0$ or $\lambda<0$, respectively.

 Furthermore, we say that a harmonic-Ricci soliton$((M,g),(N,h),X,\varphi)$ is a {\bf Hessian-Ricci soliton} 
 if the traceless part of ${\rm Hess} (\varphi)$ vanishes in $(M,g)$, namely, it satisfies the following:
   \begin{equation}\label{Eq.RHessS}
    \left\{
\begin{aligned}
&\Ric-\alpha \nabla\varphi\otimes\nabla\varphi+\frac{1}{2}\mathfrak{L}_Xg=\lambda g,\\
&{\rm Hess}\,(\varphi)=\frac1n d\varphi(X) g,
\end{aligned}
\right.
 \end{equation}
\end{definition}


 \begin{definition}\label{GRHS}
  A harmonic-Ricci soliton is called gradient if the vector field is the gradient of a smooth function $f$ on $M$, that is , $X=\nabla f$.
  Denote the gradient harmonic-Ricci soliton by $((M,g),(N,h),f,\varphi)$.  Gradient harmonic-Ricci solitons with respect to $\alpha$ and $\lambda$ satisfies:
  \begin{equation}\label{1.2}
      \left\{
\begin{aligned}
&\Ric-\alpha \nabla\varphi\otimes\nabla\varphi+ \mathrm{Hess}(f)=\lambda g,\\
&\tau_{g}(\varphi)=d\varphi(\nabla f),
\end{aligned}
\right.
  \end{equation}
 Here, the smooth function f is called the potential function.

   Similarly, we define $((M,g),(N,h),f,\varphi)$ as a {\bf Hessian-Ricci gradient soliton} with respect to $\alpha$ and $\lambda$ if it satisfies:     
  \begin{equation}\label{Eq.GRHessS}
  \left\{
\begin{aligned}
&\Ric-\alpha \nabla\varphi\otimes\nabla\varphi+ \mathrm{Hess}(f)=\lambda g,\\
&{\rm Hess}\,(\varphi)=\frac1n d\varphi(\nabla f) g.
\end{aligned}
   \right.
  \end{equation}
\end{definition}
Based on  M$\ddot{\text{u}}$ller's result in \cite{muller2012ricci}, Tadano \cite{tadano2016gap} proved a gap theorem for harmonic-Ricci soliton with compact domain by showing a necessary and sufficient condition for soliton to be harmonic-Einstein.
  Abolarinwa \cite{abolarinwa2019gap} improved this result with the gradient almost shrinking harmonic-Ricci soliton.
 Anselli \cite{anselli2022rigidity} proved a rigidity theorem for gradient shrinking harmonic-Ricci solitons with parallel $\varphi-$Ricci tensor.
 Guo-Philipowski-Thalmaier \cite{Guo-Philipowski-Thalmaier2015} obtained a rigidity theorem for compact steady and expanding harmonic-Ricci solitons.

On the other hand, we recall that for the case of  Ricci flow, the Hamilton-Ivey estimate \cite{Hamilton1988the,Ivey1993Ricci} shows that three-dimensional complete Ricci shrinkers have nonnegative sectional curvatures.
Combining this with the results of Perelman \cite{perelman2003ricci} yields
that the three-dimensional gradient shrinking solitons with bounded curvatures
are $\mathbb{S}^{3}$, $\mathbb{R}^{3}$, $\mathbb{S}^{2}\times \mathbb{R}$, and their quotients.
Cao-Chen-Zhu
\cite{CaoChenZhu2008}
obtained a complete classification (without
any curvature bound assumption) of 3-dimensional complete gradient shrinking
solitons.
The first classification theorem
in dimension $n\geq 4$ was given by Gu-Zhu (\cite{GuZhu2008}, Proposition 4.1) for nonflat $\kappa$-noncollapsing rotationally symmetric gradient shrinking soliton with bounded and nonnegative sectional curvature.
Kotschwar \cite{Kotschwar2008} improved this result by removing the condition on bounds of the
curvature.
For general case of dimension $n\geq 4$ and vanishing Weyl tensor,
Ni-Wallach \cite{ni2007classification}
obtained the classification results with 
$W=0$, nonnegative Ricci curvature and curvature tensor at most exponential growth.
Peterson-Wylie \cite{petersen2010classification} proved another classification result on locally conformally flat manifolds with finite integration of curvature tensor $\int_M|{\rm Ric}|^2e^{-f}d{\rm vol}_g<\infty$.
Zhang \cite{zhang2009gradient} removed the assumption that Ricci curvature is nonnegative in Ni-Wallach's result \cite{ni2007classification} by some algebraic tools, and gave the full classification
of gradient shrinking Ricci solitons when $W=0$.
Coincidentally, Munteanu-Sesum\cite{munteanu2013gradient} proved the integration of curvature tensor holds true naturally for gradient shrinking Ricci soliton with vanishing Weyl tensor.
Moreover, they gave the classification of gradient shrinking Ricci soliton with harmonic Weyl tensor.
Later in 2014, Fern\'andez-Garc\'ia\cite{Fernandez2014note} gave the classication of simple connected locally conformally flat gradient steady or shrinking soliton by showing that any gradient Ricci soliton with vanishing Weyl tensor (shrinking, steady or expanding and not necessarily complete) is locally a warped product.

In this paper, we will first prove the following full classification for
complete gradient shrinking harmonic-Ricci solitons with semipositive Weyl-Ricci tensor (see Definition \ref{WeylRicci} below).
 Our method mainly relies on a Yau-Naber type Liouville theorem on the drift Laplacian of the $\varphi$-Ricci tensor (see Definition \ref{phi-curvature}) . 
\begin{definition}\label{WeylRicci}
  Let $(M^n,g)$ and $(N^m,h)$ be two Riemannian manifolds, $\varphi: M \rightarrow N$ a smooth map from $M$ to $N$. Define the {\it Weyl-Ricci tensor} $H^\varphi$ as follows:
  \begin{equation}\label{weylcondition}
    H^\varphi:=\langle \Ric^\varphi, W\rangle+\frac{\alpha}{n-2}\langle \Ric^\varphi,\nabla\varphi\otimes\nabla\varphi\rangle g+\frac{\alpha}{(n-1)(n-2)}\left(\Ric^\varphi-S^\varphi g\right)|\nabla\varphi|^2,
\end{equation}
where for any orthonormal frames $\{ E_k, \   \ k=1,2,\cdots,n \}$ on $M$, 
\begin{equation*}
    \langle \Ric^\varphi, W\rangle :=\sum_{k,l=1}^{n}R^\varphi_{k l}W(E_k,\cdot,E_l,\cdot).
\end{equation*}

Specifically, when $\varphi$ is constant, denote the  Weyl-Ricci tensor  by $H$, namely,
\begin{equation*}\label{H-varphi}
  H=\langle \Ric, W\rangle.
\end{equation*}
\end{definition}

\begin{theorem}\label{main thm}
  Let $((M^n,g),(N^m,h),f,\varphi)$ be a complete shrinking gradient harmonic-Ricci soliton of dimension $n\geq 3$ with semipositive Weyl-Ricci tensor $H^\varphi$. If  
   ${\rm Hess} (\varphi)(E,E)=c\tau(\varphi) $
  holds for a unit eigenvector $E$ corresponding to the smallest eigenvalue of  $\Ric^\varphi$ and a constant $c\geq \frac{1}{n}$,
  then $M$ must be a finite quotient of $\mathbb{R}^n$ , $\mathbb{N}^{n-1}\times \mathbb{R}$ or $\mathbb{N}^n$, where $\mathbb{N}$  is harmonic-Einstein (see Definition \ref{Hessian-Einstein}). 
\end{theorem}

\begin{example}\label{ex.01}
   Let $M=\mathrm{SU}(2)\times \mathbb{R}$, where $\theta^1,\theta^2,\theta^3$ are the standard left-invariant $1$-forms on $\mathrm{SU}(2)$ satisfying
\begin{equation*}
d\theta^i=-\varepsilon_{ijk}\,\theta^j\wedge \theta^k,
\end{equation*}
and $t$ is the coordinate on $\mathbb R$. Equip $M$ with the Riemannian metric
\begin{equation*}
g=(\theta^1)^2+(\theta^2)^2+(\theta^3)^2+dt^2.
\end{equation*}
In the orthonormal coframe $\omega^1=\theta^1,\ \omega^2=\theta^2,\ \omega^3=\theta^3,\ \omega^4=dt$, the Ricci tensor is
\begin{equation*}
\Ric=\operatorname{diag}(1,1,1,0).
\end{equation*}
Let $\varphi=\varphi(t)$ and $f=f(t)$ be smooth functions depending only on $t$. 
Considering the system of equations for harmonic-Ricci solitons, a direct substitution of the above metric and the corresponding Hessian and tensor products gives $\lambda=1$ and the algebraic relation
\begin{equation*}
\left\{
  \begin{aligned}
 f''&=\alpha(\varphi')^2+1,\\
  \varphi''&=\varphi'\cdot f', 
  \end{aligned}
\right.
\end{equation*}
where the prime denotes differentiation with respect to $t$.
Denote $u=\varphi'$ with $u=u(t)$, then we have that $f'=(\ln u)'$ and the above system of  equations reduces to the ODE
\begin{equation*}
(\ln u)'' = \alpha\,u^2 + 1.
\end{equation*}
 Under suitable initial conditions $u(0), u'(0)$, this ODE admits nontrivial solutions, which gives  a non-constant solution $(\varphi(t),f(t))$.

Thus we have constructed a harmonic-Ricci soliton $(M,\mathbb R, f, \varphi)$ which is not harmonic-Einstein.   The $\varphi$-Ricci tensor takes the diagonal form as follows:
\begin{equation}\label{matrix}
\Ric^{\varphi} = \operatorname{diag}(1,1,1,-\alpha (\varphi')^2)
\end{equation}

It is straightforward to see that the direction corresponding to the smallest eigenvalue is $\partial_t$, along which the condition ${\rm Hess} (\varphi)(E,E)=\tau(\varphi) $ holds. 

However, a direct computation shows that for the $E$ direction,
\begin{equation*}
  \begin{aligned}
      H^\varphi(E,E) &= \langle \Ric^\varphi, W\rangle_{11}+\frac{\alpha}{2}\langle \Ric^\varphi,\nabla\varphi\otimes\nabla\varphi\rangle g(E,E) 
      +\frac{\alpha}{6} [R_{11}^\varphi-S^\varphi g(E,E)] |\nabla\varphi|^2\\
     &= \frac{\alpha}{2}\left(-\alpha u^4\right)+\frac{\alpha}{6}(\alpha u^2-2)u^2\\
     &= -\frac{1}{3}(\alpha^2 u^4+\alpha u^2)<0.
  \end{aligned}
\end{equation*}
This means that the condition on the Weyl-Ricci tensor $H^\varphi$  in Theorem \ref{main thm} is sharp.

\end{example}

\begin{corollary}\label{hessian thm}
   Let $((M^n,g),(N^m,h),f,\varphi)$ be a complete shrinking gradient Hessian-Ricci soliton of dimension $n\geq 3$ with semipositive Weyl-Ricci tensor $H^\varphi$,
  then $M$ must be a finite quotient of $\mathbb{R}^n$ , $\mathbb{N}^{n-1}\times \mathbb{R}$ or $\mathbb{N}^n$, where $\mathbb{N}$ is Hessian-Einstein (see Definition \ref{Hessian-Einstein}).  
\end{corollary}

When $\varphi$ is constant, it reduces to the usual Ricci soliton case, then we have

\begin{corollary}\label{cor_RS}
Any gradient shrinking Ricci soliton $M^n$ of dimension $n\geq 3$ with semipositive Weyl-Ricci tensor $H$ 
  must be finite quotient of $\mathbb{R}^n$ , $\mathbb{S}^{n-1}\times \mathbb{R}$ or $\mathbb{S}^n$.
\end{corollary}

\begin{remark}
In particular, when  $W=0$, the Weyl-Ricci tensor  condition always holds, in this case  the above result is obtained by Zhang \cite{zhang2009gradient}.
\end{remark}

Similar to the definition of the Weyl tensor, we can define the $\varphi$-Weyl tensor (see  definition \ref{phi-curvature} ) and obtain the following rigidity result:

\begin{theorem}\label{minor thm}
Let $((M^n,g),(N^m,h),X,\varphi)$ be a complete harmonic-Ricci soliton of dimension $n\geq 3$ such that $W^\varphi=0$, then $M$ must be a Ricci soliton.
\end{theorem}
 \begin{remark}
 To our knowledge about this kind of rigidity of harmonic-Ricci solitons, the only result was given by Zhu \cite{zhu2017relation} which says that any shrinking or steady harmonic-Ricci soliton must be a Ricci soliton when the sectional curvature of the target manifold are bounded above by $\frac{\alpha}{m}$.
Different from Zhu's method by using the properties of harmonic map and the curvature condition of the target manifold $N$, we get the above rigidity result by analyzing the $\varphi$-Weyl curvature itself.
\end{remark}

\vskip12pt
Furthermore, one can define the half $\varphi$-Weyl tensor (see definition \ref{half weyl}), and as an application of Theorem \ref{minor thm}, we obtain the following:
\begin{theorem}\label{cor1}
   Let  $((M^4,g),(N,h),f,\varphi)$ be a four dimensional complete gradient steady harmonic-Ricci soliton with vanishing half $\varphi$-Weyl tensor, that is, either $(W^\varphi)^+=0$ or $(W^\varphi)^-=0$ holds true, then $M$ is either a Ricci soliton, or $((M^4,g),(N,h),f,\varphi)$ is   harmonic-Einstein.
\end{theorem}

\begin{remark}
In \cite{chen2015four}, among other things, Chen-Wang  gave a classification result for four dimensional  steady Ricci soliton with vanishing half Weyl tensor.
 Theorem \ref{cor1}   extends the  result in \cite{chen2015four}.
\end{remark}

This paper is organized as follows: In section 2, we fix our notations and collect the necessary
preliminaries on $\varphi-$curvatures, harmonic-Einstein manifolds, harmonic-Ricci solitons and some curvature formulas.
Section 3 provides necessary results about $f-$Laplacian of $\varphi-$curvatures.
Section 4 provides proof of Theorem \ref{main thm}.
The last section provides some properties of the eigenvector of $\varphi-$Ricci curvature and we give the proof of Theorem \ref{minor thm}, Theorem \ref{cor1}.

\section{Preliminaries}

First we give the definition of the harmonic-Einstein manifold.
\begin{definition}\label{Hessian-Einstein}[\cite{williams2015results}]\label{harmonic Einstein}
  The 4-tuple $((M,g),(N,h),\varphi,\lambda)$ is said to be $harmonic$-$Einstein$ if it satisfies the coupled system
\begin{equation*}\label{hE}
 \left\{
\begin{aligned}
   &{\rm Ric}_g-\alpha \nabla\varphi\otimes\nabla\varphi=\lambda g , \\
   &\tau_g(\varphi)=0 .
\end{aligned}
\right.
\end{equation*}
where ${\rm Ric}_g$ denotes the Ricci tensor with respect to the metric $g$, $\alpha\in \mathbb{R}$ is a real constant, $\nabla\varphi\otimes\nabla\varphi:=\varphi^*h$ is the pull-back of the metric $h$ via $\varphi$ and $\tau_g(\varphi):={\rm tr}_g\nabla d\varphi$ denotes the tension field of $\varphi$ with respect to $g$.

    We say that $((M,g),(N,h),\varphi,\lambda)$ is  {\bf Hessian-Einstein }if 
    \begin{equation*}\label{hessE}
 \left\{
\begin{aligned}
   &{\rm Ric}_g-\alpha \nabla\varphi\otimes\nabla\varphi=\lambda g , \\
   &{\rm Hess}\,(\varphi)=0.
\end{aligned}
\right.
\end{equation*}
\end{definition}

\begin{definition}\label{phi-curvature}
  The $\varphi-$Ricci curvature is defined by
  \begin{equation}\label{Ricci}
    \Ric^\varphi:=\Ric -\alpha \nabla\varphi\otimes\nabla\varphi,
  \end{equation}
  and we denote its trace by $S^\varphi$ and call it $\varphi-$scalar curvature.
  The $\varphi-$Schouten curvature is given by
  \begin{equation}\label{schouten}
    A^\varphi:=\Ric^\varphi-\frac{S^\varphi}{2(n-1)}g.
  \end{equation}
  For manifold $M^n$ of dimension $n\geq 3$, we define the $\varphi-$Weyl tensor by
  \begin{equation}\label{weyl}
    W^\varphi:=Riem-\frac{1}{n-2}A^\varphi\KN g,
   \end{equation}
where $\KN$ denotes the Kulkarni-Nomizu product of two  symmetric (0,2)-tensors, that is,
\begin{equation*}
\begin{aligned}
  (T \KN V)(X, Y, Z, W)=&T(X, Z) V(Y, W)-T(X, W) V(Y, Z)+T(Y, W) V(X, Z)\\
  &-T(Y, Z) V(X, W).
\end{aligned}
\end{equation*}
\end{definition}
\begin{definition}\label{half weyl}
  On an oriented four dimensional manifold $M$, the Hodge star $\star: \wedge^2 M \rightarrow \wedge^2 M$ has eigenvalues 1 and -1. Thus we can break $\wedge^2 M=\wedge^{+} M+\wedge^{-} M$ according to the eigenspaces of $\star$. Given a basis $\left\{e_1, e_2, e_3, e_4\right\}$ of $T_p M$, for any pair $(i j), 1 \leq i \neq j \leq 4$, denote $\left(i^{\prime} j^{\prime}\right)$ to be the dual of $(i j)$. Then for any ( 0,4 )-tensor $T$, its (anti-)self-dual part is
\begin{equation*}\label{half tensor}
  T_{i j k l}^{ \pm}=\frac{1}{4}\left(T_{i j k l} \pm T_{i j k^{\prime} l^{\prime}} \pm T_{i^{\prime} j^{\prime} k l}+T_{i^{\prime} j^{\prime} k^{\prime} l^{\prime}}\right).
\end{equation*}
 The (anti-)self-dual part of $\varphi$-Weyl tensor are called half $\varphi$-Weyl tensor.
\end{definition}
From the definition of anti-self-dual part of tensor $T$, it is obvious that
\begin{equation*}
  T_{i j k l}^{-}=-T_{i^{\prime} j^{\prime} k l}^{-},
\end{equation*}
that is, anti-self-dual part of $\varphi$-Weyl tensor satisfies that
\begin{equation}\label{anti}
  (W^{\varphi}_{1 2 k l})^{-}=-(W^{\varphi}_{3 4 k l})^{-},\quad  (W^{\varphi}_{1 3 k l})^{-}=-(W^{\varphi}_{4 2 k l})^{-},\quad(W^{\varphi}_{1 4 k l})^{-}=-(W^{\varphi}_{2 3 k l})^{-}.
\end{equation}

\begin{lemma}\label{lem2.5-basic results}
  For gradient harmonic-Ricci solitons, we have
     \begin{equation}\label{3.1-1}
                 \nabla_{\nabla f}{\rm Ric}^\varphi+{\rm Ric}^\varphi\circ\,(\lambda I-{\rm Ric}^\varphi\,)=\frac{1}{2}\nabla_\cdot\nabla S^\varphi+R(\cdot,\nabla f\,)\nabla f.
               \end{equation}
    \begin{equation}\label{3.1-2}
                \nabla_Y {\rm Ric}^\varphi(\, X, Z\,)-\nabla_Z{\rm Ric}^\varphi(\,X,Y\,)=R(X,Y,Z\, ,\,\nabla f).
              \end{equation}
     \begin{equation}\label{3.1-3}
                 (\di\ Riem\,)(\,X,Y,Z\,)=R(\,\nabla f,X,Y,Z\,)+\alpha (\nabla_Y\nabla_X\varphi\nabla_Z\varphi-\nabla_Y\varphi\nabla_Z\nabla_X\varphi\,).
               \end{equation}
   \begin{equation}\label{3.1-4}
                 ({\rm div}\ {\rm Ric}^\varphi)(X)=\frac{1}{2}\nabla_XS^\varphi-\alpha\tau(\varphi)\nabla_X\varphi.
               \end{equation}
Here and in the sequel, $\tau(\varphi)\equiv\tau_g(\varphi)$.
\end{lemma}
\begin{proof}\label{pf of lem3.1}
Fix a point $p$, let $E$ be a vector field with $\nabla E=0$ at p. By the definition of curvature tensor, we have
 \begin{equation}\label{lem3.1-1}
   R(E,\nabla f)\nabla f=\nabla_E\nabla_{\nabla f}\nabla f-\nabla_{\nabla f}\nabla_E\nabla f.
 \end{equation}
Then, by direct calculations, we have
\begin{equation*}\label{lem3.1-2}
\begin{aligned}
  \nabla_E\nabla_{\nabla f}\nabla f
=&-\nabla_E ({\rm Ric}^\varphi(\nabla f))+{\rm Ric}^\varphi(\nabla_E\nabla f)\\
  &=-\frac{1}{2}\nabla_E\nabla S^\varphi+{\rm Ric}^\varphi(\lambda I-{\rm Ric}^\varphi(E)).
  \end{aligned}
\end{equation*}

Meanwhile, it is obvious that
\begin{equation}\label{lem3.1-3}
\nabla_{\nabla f}\nabla_E\nabla f=-\nabla_{\nabla f}{\rm Ric}^\varphi(E).
\end{equation}

Hence we have
\begin{equation}\label{lem3.1-4}
  R(E,\nabla f)\nabla f=-\frac{1}{2}\nabla_E\nabla S^\varphi+{\rm Ric}^\varphi(\lambda I-{\rm Ric}^\varphi)(E)+\nabla_{\nabla f}{\rm Ric}^\varphi(E),
\end{equation}
equation \eqref{3.1-1} is proved.

 Equation \eqref{3.1-2} can be proved by using the Ricci identity directly:
 \begin{equation}\label{lem3.1-5}
 \begin{aligned}
 \nabla_X{\rm Ric}^\varphi(Y)-\nabla_Y{\rm Ric}^\varphi(X)=&\nabla_X {\rm Hess}\, f(Y)-\nabla_Y{\rm Hess }\,f(X)\\
 &=\nabla_X\nabla_Y \nabla f-\nabla_Y\nabla_X \nabla f\\
 &=-R(X,Y)\nabla f.
 \end{aligned}
 \end{equation}
  For \eqref{3.1-3}, we have
  \begin{equation*}\label{lem3.1-6}
  \begin{aligned}
    ({\rm div}\ Riem\,)(\,X,Y,Z\,)=&\nabla_{E_i}R(E_i,X,Y,Z)\\
    &=\nabla_Y{\rm Ric}(X,Z)-\nabla_Z{\rm Ric}(X,Y)\\
    &=R(\,\nabla f,X,Y,Z\,)+\alpha (\nabla_Y\nabla_X\varphi\nabla_Z\varphi-\nabla_Y\varphi\nabla_Z\nabla_X\varphi\,).
    \end{aligned}
  \end{equation*}
Here in the third equality we have used the soliton equation.

 Equation \eqref{3.1-4} can be obtained directly by taking trace from the above equality.
\end{proof}
\vskip12pt
Now we need to introduce a lemma in \cite{anselli2022rigidity} which will be useful in the proof of our main theorem.
\begin{lemma}\label{finite measure}{\rm \cite[lemma 6.3]{anselli2022rigidity}}
  Let $((M,g),(N,h),f,\varphi)$  be a complete gradient shrinking harmonic-Ricci soliton with $\alpha$, $\lambda>0$, $\varphi:M\rightarrow N$ smooth.
  Then for every positive constant $\mu$ we have :
  \begin{equation*}\label{positive integral}
    \int_{M}|{\rm Ric}^\varphi|^2e^{-\mu f}<+\infty.
  \end{equation*}
\end{lemma}

In particular, we have that $|{\rm Ric}^\varphi|\in L^2(e^{-f}d{\rm vol}_g)$.
\hfill   $\Box$

\section{$f$-Laplacian of $\varphi$-curvatures}

In this section, we'll give some calculations of the drift Laplacian of $\varphi$-curvatures, which will be useful in our proofs.

First, we define $f$-Laplacian as follows:
\begin{equation}
  \Delta_f:=\Delta-\nabla_{\nabla f}.
\end{equation}
We then obtain the following formulas, the global analogues of those in \cite[Prop.3.17]{anselli2022rigidity}
\begin{lemma}\label{lem3.2-laplacian}
  For gradient harmonic-Ricci solitons, we have
 \begin{equation}\label{lem3.2-1}
\begin{aligned}
   \Delta_f{\rm Ric}^\varphi(X,Y)=&2\lambda{\rm Ric}^\varphi(X,Y)-2R(E_i,X,{\rm Ric}^\varphi(E_i),Y)\\
&-2\alpha\tau(\varphi)\nabla_X\nabla_Y\varphi+\alpha(\nabla_Y\varphi\nabla_{{\rm Ric}^\varphi(X)}\varphi+\nabla_X\varphi\nabla_{{\rm Ric}^\varphi(Y)}\varphi),
\end{aligned}
 \end{equation}
 and
\begin{equation}\label{lem3.2-2}
 \Delta_f S^\varphi=2\lambda S^\varphi-2|{\rm Ric}^\varphi|^2-2\alpha|\tau(\varphi)|^2.
\end{equation}
\end{lemma}
\begin{proof}\label{pf of lem3.2}
  Fix a point $p$, let $X,Y$ be vector fields with $\nabla X=\nabla Y=0$ at  $p$.
\begin{equation*}\label{lem3.2-3}
\begin{aligned}
  \Delta{\rm Ric}^\varphi&(X,Y)=\sum_i\nabla_{E_i}(\nabla_{E_i}{\rm Ric}^\varphi(X,Y))\\
=&\sum_i\nabla_{E_i}(R(\nabla f,X,E_i,Y))+\nabla_{E_i}\nabla_Y{\rm Ric}^\varphi(X,E_i)\\
=&R(\nabla f,X,\nabla f,Y)+\lambda {\rm Ric}(X,Y)-2R({\rm Ric}^\varphi(E_i),X,E_i,Y)+{\rm Ric}(Y,{\rm Ric}^\varphi(X))\\
&+\alpha(\nabla_{\nabla f}\nabla_Y\varphi\nabla_X\varphi-\nabla_{\nabla f}\varphi\nabla_X\nabla_Y\varphi)+\nabla_Y({\rm div}\  {\rm Ric}^\varphi(X))\\
=&R(\nabla f,X,\nabla f,Y)+\lambda {\rm Ric}(X,Y)-2R({\rm Ric}^\varphi(E_i),X,E_i,Y)+{\rm Ric}(Y,{\rm Ric}^\varphi(X))\\
&+\frac{1}{2}\nabla_Y\nabla_X S^\varphi-2\alpha\nabla_X\nabla_Y\varphi\tau(\varphi)-\alpha\lambda\nabla_X\varphi\nabla_Y\varphi\\
&+\alpha(\nabla_Y\varphi\nabla_{{\rm Ric}^\varphi(X)}\varphi+\nabla_X\varphi\nabla_{{\rm Ric}^\varphi(Y)}\varphi)\\
=&\lambda {\rm Ric}^\varphi(X,Y)-2R({\rm Ric}^\varphi(E_i),X,E_i,Y) -2\alpha\nabla_X\nabla_Y\varphi\tau(\varphi)+\frac{1}{2}\nabla_Y\nabla_X S^\varphi\\
&+\alpha(\nabla_Y\varphi\nabla_{{\rm Ric}^\varphi(X)}\varphi+\nabla_X\varphi\nabla_{{\rm Ric}^\varphi(Y)}\varphi)+R(\nabla f,X,\nabla f,Y)+{\rm Ric}^\varphi({\rm Ric}^\varphi(X),Y)\\
=&\nabla_{\nabla f}{\rm Ric}^\varphi(X,Y)+2\lambda{\rm Ric}^\varphi(X,Y)-2R(E_i,X,{\rm Ric}^\varphi(E_i),Y)-2\alpha\tau(\varphi)\nabla_X\nabla_Y\varphi\\
&+\alpha(\nabla_Y\varphi\nabla_{{\rm Ric}^\varphi(X)}\varphi+\nabla_X\varphi\nabla_{{\rm Ric}^\varphi(Y)}\varphi).
\end{aligned}
\end{equation*}

Thus equation \eqref{lem3.2-1} is proved.
Consequently, substituting  $X=Y=E_i$ (where $\nabla E_i=0$) in the first equation yields the second equation.
\end{proof}

 By the decomposition of Weyl curvature
\begin{equation*}\label{lem3.3-2}
  Riem=W+\frac{1}{n-2}{\rm Ric}\KN g-\frac{S}{2(n-1)(n-2)}g\KN g,
\end{equation*}
we have the following lemma:

\begin{lemma}\label{lem3.3-desposition}
 For gradient harmonic-Ricci solitons,
\begin{equation*}\label{lem3.3-1}
\begin{aligned}
   \Delta_f{\rm Ric}^\varphi(Y,Y)=&\frac{4}{n-2} \Ric^\varphi(Y,\Ric^\varphi(Y)) - \frac{2n}{(n-1)(n-2)} S^\varphi \Ric^\varphi(Y,Y)\\
   &- \frac{2\alpha}{(n-1)(n-2)} \Ric^\varphi(Y,Y) |\nabla\varphi|^2- \frac{2}{n-2} \left( |\Ric^\varphi|^2 - \frac{(S^\varphi)^2}{n-1} \right) |Y|^2\\
   &+2\lambda \Ric^\varphi(Y,Y) - 2\alpha \tau(\varphi)\nabla_Y\nabla_Y\varphi - 2W(E_i,Y,\Ric^\varphi(E_i),Y)+ \frac{2n\alpha}{n-2} \nabla_Y\varphi\nabla_{\Ric^\varphi(Y)}\varphi \\
   &- \frac{2\alpha}{n-2} \Ric^\varphi(\nabla\varphi, \nabla\varphi)|Y|^2 - \frac{2\alpha}{n-2} S^\varphi |\nabla_Y\varphi|^2 + \frac{2\alpha}{(n-1)(n-2)} S^\varphi |Y|^2 |\nabla\varphi|^2.
\end{aligned}
\end{equation*}
\end{lemma}
\begin{proof}\label{pf of lem3.3}
Suppose $X=Y$ in \eqref{lem3.2-1}, we have
\begin{equation}\label{lem3.3-3}
 \begin{aligned}
   \Delta_f{\rm Ric}^\varphi(Y,Y)=&2\lambda{\rm Ric}^\varphi(Y,Y)-2R(E_i,Y,{\rm Ric}^\varphi(E_i),Y)
\\
&-2\alpha\tau(\varphi)\nabla_Y\nabla_Y\varphi+2\alpha\nabla_Y\varphi\nabla_{{\rm Ric}^\varphi(Y)}\varphi.
\end{aligned}
\end{equation}
Assume that $E_i$ is an orthonormal frame that diagonalizes the $\varphi-$Ricci tensor ${\rm Ric}^\varphi(E_i)=\rho_iE_i$ and $\nabla E_i=0$ , then
\begin{equation*}
  {\rm Ric}^\varphi(Y)= \sum_i g(Y,E_i)\rho_iE_i,
\end{equation*}
\begin{equation*}
{\rm Ric}^\varphi(Y,Y)=\sum_i\rho_i(g(Y,E_i))^2,
\end{equation*}
\begin{equation*}
{\rm Ric}^\varphi(Y,{\rm Ric}^\varphi(Y))=\sum_i{\rm Ric}^\varphi(Y,g(Y,E_i)\rho_iE_i),
\end{equation*}
\begin{equation*}
S^\varphi=g(\rho_iE_i,E_i)=\sum_ig({\rm Ric}^\varphi(E_i),E_i).
\end{equation*}
Then we have that
\begin{equation*}
\begin{aligned}
R(E_i,& Y, \Ric^\varphi(E_i), Y) = W(E_i, Y, \Ric^\varphi(E_i), Y) + \frac{1}{n-2}\lbrack\Ric(E_i, Ric^\varphi(E_i))g(Y, Y) \\
&- \Ric(E_i, Y)g(Y, \Ric^\varphi(E_i)) + \Ric(Y, Y)g(\Ric^\varphi(E_i), E_i)
- \Ric(Y, Ric^\varphi(E_i))g(E_i, Y)\rbrack\\
& - \frac{S}{(n-2)(n-1)}\lbrack g(E_i, \Ric^\varphi(E_i))g(Y, Y)
- g(Y, E_i)g(Y, \Ric^\varphi(E_i))\rbrack\\
&= W(E_i, Y, \Ric^\varphi(E_i), Y) + \frac{\alpha}{n-2}\lbrack\nabla_{E_i}\varphi\nabla_{\Ric^\varphi(E_i)}\varphi g(Y, Y) - \nabla_{E_i}\varphi\nabla_Y\varphi g(Y, \Ric^\varphi(E_i))\\
&+ |\nabla_Y\varphi|^2g(E_i, \Ric^\varphi(E_i)) - \nabla_Y\varphi\nabla_{\Ric^\varphi(E_i)}\varphi g(E_i, Y)\rbrack - \frac{\alpha|\nabla\varphi|^2}{(n-1)(n-2)}\lbrack g(E_i, \Ric^\varphi(E_i))g(Y, Y) \\
&- g(Y, E_i)g(Y, \Ric^\varphi(E_i))\rbrack
+ \frac{1}{n-2}\lbrack\Ric^\varphi(E_i, \Ric^\varphi(E_i))g(Y, Y) - \Ric^\varphi(E_i, Y)g(Y, \Ric^\varphi(E_i)) \\
&+ \Ric^\varphi(Y, Y)\Ric^\varphi(E_i, E_i) - \Ric^\varphi(Y, \Ric^\varphi(E_i))g(E_i, Y)\rbrack\\
&- \frac{S^\varphi}{(n-1)(n-2)}\lbrack\Ric^\varphi(E_i, E_i)g(Y, Y) - g(Y, E_i)g(Y, Ric^\varphi(E_i))\rbrack\\
&= W(E_i, Y, Ric^\varphi(E_i), Y) + \frac{\alpha}{n-2}\lbrack\nabla_{E_i}\varphi\nabla_{Ric^\varphi(E_i)}\varphi g(Y, Y) - 2\nabla_Y\varphi\nabla_{Ric^\varphi(Y)}\varphi + S^\varphi|\nabla_Y\varphi|^2\rbrack\\
&- \frac{\alpha}{(n-1)(n-2)}\left(S^\varphi|Y|^2 - Ric^\varphi(Y, Y)\right)|\nabla\varphi|^2
+ \frac{1}{n-2}\lbrack|\Ric^\varphi|^2|Y|^2 - 2\Ric^\varphi(Y, \Ric^\varphi(Y))\\
&+ S^\varphi \Ric^\varphi(Y, Y)\rbrack
- \frac{1}{(n-1)(n-2)}\lbrack(S^\varphi)^2|Y|^2 - S^\varphi Ric^\varphi(Y, Y)\rbrack\\
&= W(E_i, Y, Ric^\varphi(E_i), Y) + \frac{\alpha}{n-2}\nabla_{E_i}\varphi\nabla_{Ric^\varphi(E_i)}\varphi|Y|^2 - \frac{2\alpha}{n-2}\nabla_Y\varphi\nabla_{Ric^\varphi(Y)}\varphi + \frac{\alpha}{n-2}S^\varphi|\nabla_Y\varphi|^2\\
&- \frac{\alpha}{(n-1)(n-2)}S^\varphi|Y|^2|\nabla\varphi|^2 + \frac{\alpha}{(n-1)(n-2)}\Ric^\varphi(Y, Y)|\nabla\varphi|^2
+ \frac{1}{n-2}|\Ric^\varphi|^2|Y|^2 \\
&- \frac{2}{n-2}\Ric^\varphi(Y, \Ric^\varphi(Y)) + \frac{n}{(n-1)(n-2)}S^\varphi \Ric^\varphi(Y, Y) - \frac{1}{(n-1)(n-2)}(S^\varphi)^2|Y|^2.
\end{aligned}
\end{equation*}

Substituting this into \eqref{lem3.3-3} we can derive the desired conclusion.
\end{proof}

\section{Proof of theorem \ref{main thm}}

Before the proof of Theorem \ref{main thm}, we introduce the following necessary lemmas. The first one is a strengthening of Naber's Liouville Theorem\cite{naber2006some} proved by Wei-Wylie \cite{Wei2009Comparison} and the other is a tensor minimum principle from \cite{petersen2010classification}.

\begin{lemma}[\cite{Wei2009Comparison}]\label{lem4.1}
 Let $((M,g),(N,h),f,\varphi)$ be a complete gradient shrinking harmonic-Ricci soliton with $\alpha>0$.
 Then the measure $e^{-f} d \mathrm{vol}_g$ is finite on $M$. If $0\leq u\leq e^{ad^2(\cdot, p)}$ for some $a <\lambda / 2$ and fixed point $p$,  $\Delta_h u\leq 0$ with finite h-volume, then $u$ is constant.
\end{lemma}
Proof of Lemma \ref{lem4.1} is mainly based on the volume comparison theorem in \cite[Theorem 4.1]{Wei2009Comparison}.
\begin{proof}
From the soliton equation, we have that
\begin{equation}\label{pflem4.1-1}
 \lambda g={\rm Ric}^\varphi+{\rm Hess} f={\rm Ric}_f-\alpha\nabla\varphi\otimes\nabla\varphi
\end{equation}
Since the soliton is shrinking, it's obvious that ${\rm Ric}_f\geq \lambda>0$, which satisfies the assumption in the Corollary 5.1 and 5.2 in \cite{Wei2009Comparison}.

Then the lemma is proved.
\end{proof}
\begin{lemma}[\cite{petersen2010classification}, Theorem 4.4]\label{lem4.3}
 Let $((M,g),(N,h),f,\varphi)$ be a complete gradient shrinking harmonic-Ricci soliton with $\alpha>0$. $T$ is a symmetric tensor on some tensor bundle such that $|T|\in L^2(e^{-f}d{\rm vol}_g)$ and satisfies
\begin{equation*}
  \Delta_f T=\lambda T+\Phi(T).
\end{equation*}
If $g(\Phi(T)(s),s)\leq 0$ for any vector field $s$,
then $T$ is nonnegative.
\end{lemma}

Now we start to prove Theorem \ref{main thm}.

\begin{proof}{\textit{of Theorem \ref{main thm}}}
  We assume that $M$ is a nonflat gradient shrinking harmonic-Ricci soliton satisfying the condition \eqref{weylcondition}. By Lemma \ref{finite measure}, we have $|{\rm Ric}^\varphi|\in L^2(e^{-f}d{\rm vol}_g)$. 

First we verify that the $\varphi-$scalar curvature is nonnegative.

From lemma \ref{lem3.2-laplacian}, we have
\begin{equation}\label{lem3.2-11*}
 \Delta_f S^\varphi=2\lambda S^\varphi-2|{\rm Ric}^\varphi|^2-2\alpha|\tau(\varphi)|^2.
\end{equation}
Denote
\begin{equation*}
  \Phi(S^\varphi)=-2|{\rm Ric}^\varphi|^2-2\alpha|\tau(\varphi)|^2\leq 0,
\end{equation*}
then from lemma \ref{lem4.3}, $S^\varphi$ is nonnegative. 
Thus, either  $S^\varphi>0$ on $M$, or $S^\varphi(x_0)=0$ for some $x_0\in M$.

Assume that $S^\varphi(x_0)=0$ for some $x_0\in M$. Since
\begin{equation*}
   \Delta_f S^\varphi(x_0)=2\lambda S^\varphi(x_0)+\Phi(S^\varphi(x_0))\leq 0,
\end{equation*}
applying the strong maximum principle, $S^\varphi\equiv 0$ on $M$. Then from \cite{anselli2020phi}, the soliton is isometric to the Euclidean space $\mathbb{R}^n$, and $\varphi$ is constant.

Now, for the case that $S^\varphi>0$ on $M$, let $ \rho_1\leq\cdots\leq\rho_n$ be the eigenvalues of ${\rm Ric}^\varphi$ and $E$ a unit field such that ${\rm Ric}^\varphi(E)=\rho_1E$ at $p\in M$. Obviously $\rho_1\leq{\rm Ric}^\varphi(E,E)$ with equality holds at $p$. Calculating at $p$ we have
\begin{equation*}\label{pf-2}
\begin{aligned}
  \Delta_f\rho_1\leq&\Delta_f{\rm Ric}^\varphi(E,E)\\
=&2\lambda\rho_1 -2\sum_{i=1}^n W(E_i,E,\Ric^\varphi(E_i),E)-2\sum_{i=1}^n\frac{\alpha}{n-2}\nabla_{E_i}\varphi \nabla_{\Ric^\varphi(E_i)}\varphi\\
&-\frac{2\alpha}{(n-1)(n-2)} ( \rho_1-S^\varphi ) |\nabla\varphi|^2
-\frac{2}{n-2} \left( |\Ric^\varphi|^2 - \frac{(S^\varphi)^2}{n-1} \right) +\frac{4}{n-2} \rho_1^2\\
&- \frac{2n}{(n-1)(n-2)} S^\varphi \rho_1- 2\alpha \tau(\varphi)\nabla_E\nabla_E\varphi
+\frac{2\alpha}{n-2}(n\rho_1-S^\varphi)|\nabla_E\varphi|^2.
\end{aligned}
\end{equation*}
 
Then by \eqref{lem3.2-11*}, we have that for $h=f-2{\rm log}(S^\varphi)$, and constant $c\geq \frac{1}{n}$:

\begin{equation*}\label{pf-3}
    \begin{aligned}
\Delta_h\left(\frac{\rho_1}{S^\varphi}\right)
&= \frac{\Delta_f \rho_1}{S^\varphi} - \frac{\rho_1 \Delta_f S^\varphi}{(S^\varphi)^2} \\
&\leq \frac{2\rho_1^2(n\rho_1 - S^\varphi)}{(n-1)(S^\varphi)^2}
+ \frac{2\left[(n-2)\rho_1 - S^\varphi\right]\left[(n-1)\sum_{j=2}^n (\rho_j)^2 - \left(\sum_{j=2}^n \rho_j\right)^2\right]}{(n-1)(n-2)(S^\varphi)^2}\\
&\quad+ \frac{2\alpha \rho_1  }{(S^\varphi)^2}|\tau(\varphi)|^2 -\frac{2\alpha  }{S^\varphi}\tau(\varphi)\nabla_E\nabla_E\varphi
 + \frac{2\alpha}{(n-2)S^\varphi} (n\rho_1 - S^\varphi) |\nabla_E\varphi|^2\\
&\quad- \frac{2}{S^\varphi} \sum_{i=1}^n W(E_i,E,\Ric^\varphi(E_i),E)
- \frac{2\alpha}{(n-2)S^\varphi} \sum_{i=1}^n \nabla_{E_i}\varphi \nabla_{\Ric^\varphi(E_i)}\varphi \\
&\quad -\frac{2\alpha(\rho_1-S^\varphi)}{(n-1)(n-2)S^\varphi}  |\nabla\varphi|^2\\
&= \frac{2\rho_1^2(n\rho_1-S^\varphi)}{(n-1)(S^\varphi)^2}+\frac{2[(n-1)\rho_1-S^\varphi][(n-1)\sum_{j=2}^{n}(\rho_j)^2-(\sum_{j=2}^{n}\rho_j)^2]}{(n-1)(n-2)(S^\varphi)^2}\\
&\quad+\frac{2\alpha \rho_1  }{(S^\varphi)^2}|\tau(\varphi)|^2 -\frac{2\alpha  }{S^\varphi}\tau(\varphi)\nabla_E\nabla_E\varphi-\frac{2H^\varphi(E,E)}{S^\varphi}
 + \frac{2\alpha}{(n-2)S^\varphi} (n\rho_1 - S^\varphi) |\nabla_E\varphi|^2\\
&= \frac{2\rho_1^2(n\rho_1-S^\varphi)}{(n-1)(S^\varphi)^2}+\frac{2[(n-1)\rho_1-S^\varphi][(n-1)\sum_{j=2}^{n}(\rho_j)^2-(\sum_{j=2}^{n}\rho_j)^2]}{(n-1)(n-2)(S^\varphi)^2}\\
&\quad+\frac{2\alpha  (\rho_1 -c S^\varphi)}{(S^\varphi)^2}|\tau(\varphi)|^2-\frac{2H^\varphi(E,E)}{S^\varphi}
 + \frac{2\alpha (n\rho_1-S^\varphi)}{(n-2)S^\varphi} |\nabla_E\varphi|^2
\end{aligned}
\end{equation*}

Since $H^\varphi$ is semipostive and $S^\varphi>0$, we have that $\Delta_h\left(\frac{\rho_1}{S^\varphi}\right)\leq 2\Gamma$, where
\begin{equation*}\label{pf-5}
\begin{aligned}
  \Gamma=&\frac{\rho_1^2(n\rho_1-S^\varphi)}{(n-1)(S^\varphi)^2}+\frac{[(n-2)\rho_1-S^\varphi][(n-1)\sum_{j=2}^{n}(\rho_j)^2-(\sum_{j=2}^{n}\rho_j)^2]}{(n-1)(n-2)(S^\varphi)^2}
\\
&+\frac{\alpha  (\rho_1 - c S^\varphi)}{(S^\varphi)^2}|\tau(\varphi)|^2
\end{aligned}
\end{equation*}

Next we need to verify that the $h-$volume is finite and the function is in $L^2(e^{-f}d{\rm vol}_g)$.

\begin{equation*}\label{finite volume}
  \int_{M}e^{-h}d{\rm vol}_g=\int_M(S^\varphi)^2e^{-f}d{\rm vol}_g<+\infty,
\end{equation*}
\begin{equation*}
  \int_{M}(\frac{\rho_1}{S^\varphi})^2 e^{-h}d{\rm vol}_g=\int_M(\rho_1)^2e^{-f}d{\rm vol}_g\leq\int_M({\rm Ric}^\varphi)^2e^{-f}d{\rm vol}_g<+\infty.
\end{equation*}

Since the inequality $\frac{\rho_1}{S^\varphi}\leq 1\leq e^{ad^2}$ and $\Delta_h(\frac{\rho_1}{S^\varphi})\leq 0$ hold,  applying the Yau-Naber type Liouville theorem (Lemma \ref{lem4.1}), we have that $\frac{\rho_1}{S^\varphi}$ is constant. 
Thus, $\Gamma$ must vanish and
\begin{equation*}\label{pf-6}
  \begin{aligned}
    \rho_1^2(n\rho_1-S^\varphi) & =0 ,\\
    [(n-2)\rho_1-S^\varphi][(n-1)\sum_{j=2}^{n}(\rho_j)^2-(\sum_{j=2}^{n}\rho_j)^2]&=0 ,\\
    (\rho_1-c S^\varphi) |\tau(\varphi)|^2 =0,\quad c&\geq \frac{1}{n}.
  \end{aligned}
\end{equation*}
The first equation implies that either $\rho_1=0$ or $\rho_1=\frac{1}{n}S^\varphi$.

When $\rho_1=0$, the second equation and the Cauchy-Schwarz identity tells that
\begin{equation*}
  \begin{aligned}
    \rho_2=\cdots=\rho_n&=\frac{S^\varphi}{n-1}.\\
   |\tau(\varphi)|^2& =0.
  \end{aligned}
\end{equation*}
Then the soliton must be a finite quotient of $\mathbb{N}^{n-1}\times \mathbb{R}$, where $\mathbb{N}$ is harmonic-Einstein.

Similarly, when $\rho_1=\frac{1}{n}S^\varphi$, we can get
    $\rho_1=\cdots=\rho_n =\frac{1}{n}S^\varphi$, that is,
\begin{equation*}
    \Ric^\varphi=\frac{S^\varphi}{n}g.
\end{equation*}
Then by \cite[Lemma 4.1]{Guo-Philipowski-Thalmaier2015}, we can derive that $\tau(\varphi)=0$.
Thus the soliton must be a finite quotient of a harmonic-Einstein $\mathbb{N}^n$.


 \end{proof}

\section{Proof of Theorem \ref{minor thm} and Theorem \ref{cor1}}

  We first give the proof of Theorem \ref{minor thm} by the properties of $\varphi$-Weyl tensor. Based on Theorem \ref{minor thm}, we prove Theorem \ref{cor1}. The crucial observation is that for harmonic-Ricci solitons, $(W^{\varphi})^{\pm}=0$ in specific circumstances actually implies that the full $\varphi$-Weyl tensor vanishes at those points where $\nabla f \neq 0$.

\begin{proof}\textit{of Theorem \ref{minor thm}}
 Recall the definition of $\varphi-$Weyl tensor, we notice that the trace of $\varphi-$Weyl tensor is
 \begin{equation*}\label{trW}
 \begin{aligned}
0&=g^{ik}W^\varphi_{ijkl} \\ &=g^{ik}[R_{ijkl}-\frac{1}{n-2}(R^\varphi_{ik}g_{jl}-R^\varphi_{il}g_{jk}+R^\varphi_{jl}g_{ik}-R^\varphi_{jk}g_{il})\\
   &\quad+\frac{S^\varphi}{(n-1)(n-2)}(g_{ik}g_{jl}-g_{il}g_{jk})] \\
   &=R_{jl}-\frac{1}{n-2}(S^\varphi g_{jl}+(n-2)R^\varphi_{jl})+\frac{S^\varphi}{(n-1)(n-2)}(n-1)g_{jl} \\
   &=R_{jl}-R^\varphi_{jl} \\
   &=\alpha(\nabla\varphi\otimes\nabla\varphi)_{jl}.
 \end{aligned}
 \end{equation*}

 Since we already assume that $\alpha $ is a positive constant, then the equality holds if and only if $\nabla\varphi\otimes\nabla\varphi=0$, that is, the harmonic-Ricci soliton is actually a Ricci soliton.
\end{proof}

Before proving Theorem \ref{cor1}, we first discuss the properties of eigenvectors of the Ricci curvature.

\begin{lemma}\label{lem5.1}
  Let $((M^n,g),(N,h),f,\varphi)$ be a gradient harmonic-Ricci soliton. Suppose that $q\in M$ is not a critical point of $f$, i.e. $|\nabla f|(q)\neq0$. Then at the point $q$, $e_1=\frac{\nabla f}{|\nabla f|}$ is an eigenvector of ${\rm Ric}^\varphi$. Furthermore, there exists a sequence $\{\lambda_i\}_{i=1}^{n}$ such that for any orthonormal basis $\{e_i;i=2, \cdots, n\}$  tangent to the level surface of $f$ at $p$, ${\rm Ric}^\varphi$ satisfies
  \begin{enumerate}
    \item ${\rm Ric}^\varphi(e_1,e_1)=0$;
    \item ${\rm Ric}^\varphi(e_i,e_j)=\lambda_i\delta_{i j} , \quad \ i,j\neq 1$;
    \item ${\rm Ric}^\varphi(e_1,e_j)=R_{1 j}^\varphi=0 ,\quad \ j\neq 1$.
  \end{enumerate}
\end{lemma}
\begin{proof}
  By Lemma \ref{lem2.5-basic results}, we have that
  \begin{equation*}\label{lem6.1-1}
    R(X,Y,Z,\nabla f)=\frac{1}{n-1}{\rm Ric}^\varphi(X,\nabla f)g(Y,Z)-\frac{1}{n-1}{\rm Ric}^\varphi(Y,\nabla f)g(X,Z).
  \end{equation*}
  Take $Z=\nabla f$, then it is clear that ${\rm Ric}^\varphi(X,\nabla f)=0$ for $X\perp\nabla f$. Hence $e_1=\frac{\nabla f}{|\nabla f|}$ is an eigenvector of ${\rm Ric}^\varphi$.
  Since  $e_2, e_3, e_4$  are tangent  to $e_1$, the theorem is proved.
\end{proof}

Notice that if we choose $\{X,Y,Z\}=\{e_2,e_3, e_4\}$ in the equation above, then
\begin{equation*}
  R_{1 i j k}=\frac{1}{n-1}{\rm R}^\varphi_{1 i}\, g_{j k}-\frac{1}{n-1}{\rm R}_{1 j}^\varphi\, g_{i k}=0.
\end{equation*}

\begin{lemma}\label{lem5.2}
Let $(M^4,g,f)$ be a four dimensional gradient harmonic-Ricci soliton and  $(W^{\varphi})^{+}=0$. Assume $q\in M$, and $|\nabla f|(q)\neq 0$. Then $W^{\varphi}=0$.
\end{lemma}

\begin{proof}
  Recall the curvature decomposition:
  \begin{equation*}
    R_{i j k l}=W^\varphi_{i j k l}+\frac{1}{n-2}(A^\varphi\KN g)_{i j k l},
  \end{equation*}
where $A^\varphi:={\rm Ric}^\varphi-\frac{1}{2(n-2)}S^\varphi g$.

Since $\{e_i\}_i$ are eigenvectors of ${\rm Ric}^\varphi$, they are also eigenvectors of $A^\varphi$. Therefore, combining with the definition of Kulkani-Nozumi product, we have
\begin{equation*}
  (A^\varphi\KN g)_{1 a b c}=0 \quad {\rm for \ all} \quad\{a,b,c\}=\{2,3,4\}.
\end{equation*}
Then from the curvature decomposition and our assumption that $(W^{\varphi})^{+}=0$, we obtain $(W^\varphi_{1 a b c})^-=0$. By \eqref{anti} we conclude that
\begin{equation*}
  (W^\varphi)^-=0,
\end{equation*}
which means that $g$ actually has vanishing $\varphi$-Weyl tensor at q.
\end{proof}

\begin{proof}\textit{of Theorem \ref{cor1}}
  First assume that the set $\left\{|\nabla f|^2 \neq 0\right\}$ is dense in $M$. Then according to Lemma \ref{lem5.2}, $W^\varphi=0$ over the same dense set. By continuity of the $\varphi$-Weyl tensor we have $W^\varphi=0$ everywhere.
  By Theorem \ref{minor thm}, $M$ must be a Ricci soliton.

  Otherwise, there must exist a subset $\Omega\subseteq M$ such that $|\nabla f|^2$ vanishes in $\Omega$.
  Then we can derive from the steady soliton equation directly that
  \begin{equation*}
    S^\varphi=-\Delta f \equiv 0 \ \, in \ \, \Omega.
  \end{equation*}

  Since $S^\varphi+|\nabla f|^2=C$ over the whole manifold $M$, where C is a constant,   we have $C=0$ in $\Omega$. Thus in the whole manifold $M$
  \begin{equation*}
    S^\varphi+|\nabla f|^2=0.
  \end{equation*}

  According to Anselli\cite[Proposition 7.3.4]{anselli2020phi}, any steady Ricci-harmonic soliton satisfies $\inf_M S^\varphi=0$.
  Thus
  \begin{equation*}
    S^\varphi=|\nabla f|^2\equiv 0\ \,over\ \, M.
  \end{equation*}
    Since $f$ is constant over the whole manifold $M$, $((M^4,g),(N,h),f,\varphi)$ is  harmonic-Einstein.
\end{proof}


\thispagestyle{empty}
\begingroup  
\bibliographystyle{abbrv} 
\bibliography{ref}

@article{tadano2016gap,
    AUTHOR = {Tadano, Homare},
     TITLE = {Gap theorems for {R}icci-harmonic solitons},
   JOURNAL = {Ann. Global Anal. Geom.},
  FJOURNAL = {Annals of Global Analysis and Geometry},
    VOLUME = {49},
      YEAR = {2016},
    NUMBER = {2},
     PAGES = {165--175},
      ISSN = {0232-704X,1572-9060},
   MRCLASS = {53C44 (53C20 53C25)},
  MRNUMBER = {3464218},
MRREVIEWER = {Yi\ Li},
       DOI = {10.1007/s10455-015-9485-x},
       URL = {https://doi.org/10.1007/s10455-015-9485-x},
}

@article{zhu2017relation,
    AUTHOR = {Zhu, Meng},
     TITLE = {On the relation between {R}icci-harmonic solitons and {R}icci
              solitons},
   JOURNAL = {J. Math. Anal. Appl.},
  FJOURNAL = {Journal of Mathematical Analysis and Applications},
    VOLUME = {447},
      YEAR = {2017},
    NUMBER = {2},
     PAGES = {882--889},
      ISSN = {0022-247X,1096-0813},
   MRCLASS = {53C44 (35C08 35R01 53C25)},
  MRNUMBER = {3573121},
MRREVIEWER = {Gurupadavva\ Ingalahalli},
       DOI = {10.1016/j.jmaa.2016.10.056},
       URL = {https://doi.org/10.1016/j.jmaa.2016.10.056},
}

@article{anselli2022rigidity,
    AUTHOR = {Anselli, Andrea},
     TITLE = {On the rigidity of harmonic-{R}icci solitons},
   JOURNAL = {Adv. Geom.},
  FJOURNAL = {Advances in Geometry},
    VOLUME = {22},
      YEAR = {2022},
    NUMBER = {2},
     PAGES = {171--198},
      ISSN = {1615-715X,1615-7168},
   MRCLASS = {53C25 (53C24)},
  MRNUMBER = {4408030},
MRREVIEWER = {Levi\ Adriano},
       DOI = {10.1515/advgeom-2022-0003},
       URL = {https://doi.org/10.1515/advgeom-2022-0003},
}

@article{muller2012ricci,
    AUTHOR = {M\"uller, Reto},
     TITLE = {Ricci flow coupled with harmonic map flow},
   JOURNAL = {Ann. Sci. \'Ec. Norm. Sup\'er. (4)},
  FJOURNAL = {Annales Scientifiques de l'\'Ecole Normale Sup\'erieure.
              Quatri\`eme S\'erie},
    VOLUME = {45},
      YEAR = {2012},
    NUMBER = {1},
     PAGES = {101--142},
      ISSN = {0012-9593,1873-2151},
   MRCLASS = {53C44 (58E20)},
  MRNUMBER = {2961788},
MRREVIEWER = {James\ Alexander\ McCoy},
       DOI = {10.24033/asens.2161},
       URL = {https://doi.org/10.24033/asens.2161},
}

@article{williams2015results,
    AUTHOR = {Williams, Michael Bradford},
     TITLE = {Results on coupled {R}icci and harmonic map flows},
   JOURNAL = {Adv. Geom.},
  FJOURNAL = {Advances in Geometry},
    VOLUME = {15},
      YEAR = {2015},
    NUMBER = {1},
     PAGES = {7--26},
      ISSN = {1615-715X,1615-7168},
   MRCLASS = {53C44 (53C25 53C43)},
  MRNUMBER = {3300708},
MRREVIEWER = {Wei-Jun\ Lu},
       DOI = {10.1515/advgeom-2014-0026},
       URL = {https://doi.org/10.1515/advgeom-2014-0026},
}

@article{ni2007classification,
    AUTHOR = {Ni, Lei and Wallach, Nolan},
     TITLE = {On a classification of gradient shrinking solitons},
   JOURNAL = {Math. Res. Lett.},
  FJOURNAL = {Mathematical Research Letters},
    VOLUME = {15},
      YEAR = {2008},
    NUMBER = {5},
     PAGES = {941--955},
      ISSN = {1073-2780},
   MRCLASS = {53C44},
  MRNUMBER = {2443993},
MRREVIEWER = {James\ Alexander\ McCoy},
       DOI = {10.4310/MRL.2008.v15.n5.a9},
       URL = {https://doi.org/10.4310/MRL.2008.v15.n5.a9},
}

@article{munteanu2013gradient,
    AUTHOR = {Munteanu, Ovidiu and Sesum, Natasa},
     TITLE = {On gradient {R}icci solitons},
   JOURNAL = {J. Geom. Anal.},
  FJOURNAL = {Journal of Geometric Analysis},
    VOLUME = {23},
      YEAR = {2013},
    NUMBER = {2},
     PAGES = {539--561},
      ISSN = {1050-6926,1559-002X},
   MRCLASS = {53C44},
  MRNUMBER = {3023848},
MRREVIEWER = {Xiang\ Gao},
       DOI = {10.1007/s12220-011-9252-6},
       URL = {https://doi.org/10.1007/s12220-011-9252-6},
}

@article{zhang2009gradient,
    AUTHOR = {Zhang, Zhuhong},
     TITLE = {Gradient shrinking solitons with vanishing {W}eyl tensor},
   JOURNAL = {Pacific J. Math.},
  FJOURNAL = {Pacific Journal of Mathematics},
    VOLUME = {242},
      YEAR = {2009},
    NUMBER = {1},
     PAGES = {189--200},
      ISSN = {0030-8730,1945-5844},
   MRCLASS = {53C44},
  MRNUMBER = {2525510},
MRREVIEWER = {James\ Alexander\ McCoy},
       DOI = {10.2140/pjm.2009.242.189},
       URL = {https://doi.org/10.2140/pjm.2009.242.189},
}

@article{petersen2010classification,
    AUTHOR = {Petersen, Peter and Wylie, William},
     TITLE = {On the classification of gradient {R}icci solitons},
   JOURNAL = {Geom. Topol.},
  FJOURNAL = {Geometry \& Topology},
    VOLUME = {14},
      YEAR = {2010},
    NUMBER = {4},
     PAGES = {2277--2300},
      ISSN = {1465-3060,1364-0380},
   MRCLASS = {53C21 (53C25 53C44)},
  MRNUMBER = {2740647},
MRREVIEWER = {Manuel\ Fern\'andez-L\'opez},
       DOI = {10.2140/gt.2010.14.2277},
       URL = {https://doi.org/10.2140/gt.2010.14.2277},
}

@article{abolarinwa2019gap,
    AUTHOR = {Abolarinwa, Abimbola},
     TITLE = {Gap theorems for compact almost {R}icci-harmonic solitons},
   JOURNAL = {Internat. J. Math.},
  FJOURNAL = {International Journal of Mathematics},
    VOLUME = {30},
      YEAR = {2019},
    NUMBER = {8},
     PAGES = {1950040, 7},
      ISSN = {0129-167X,1793-6519},
   MRCLASS = {53C21 (53C24 58J05)},
  MRNUMBER = {3985234},
MRREVIEWER = {Qihua\ Ruan},
       DOI = {10.1142/S0129167X1950040X},
       URL = {https://doi.org/10.1142/S0129167X1950040X},
}

@article {Wei2009Comparison,
    AUTHOR = {Wei, Guofang and Wylie, William},
     TITLE = {Comparison geometry for the {B}akry-{E}mery {R}icci tensor},
   JOURNAL = {J. Differential Geom.},
  FJOURNAL = {Journal of Differential Geometry},
    VOLUME = {83},
      YEAR = {2009},
    NUMBER = {2},
     PAGES = {377--405},
      ISSN = {0022-040X,1945-743X},
   MRCLASS = {53C23 (53C20)},
  MRNUMBER = {2577473},
MRREVIEWER = {Joseph\ E.\ Borzellino},
       DOI = {10.4310/jdg/1261495336},
       URL = {https://doi.org/10.4310/jdg/1261495336},
}

@article{chen2015four,
    AUTHOR = {Chen, Xiuxiong and Wang, Yuanqi},
     TITLE = {On four-dimensional anti-self-dual gradient {R}icci solitons},
   JOURNAL = {J. Geom. Anal.},
  FJOURNAL = {Journal of Geometric Analysis},
    VOLUME = {25},
      YEAR = {2015},
    NUMBER = {2},
     PAGES = {1335--1343},
      ISSN = {1050-6926,1559-002X},
   MRCLASS = {53C25},
  MRNUMBER = {3319974},
MRREVIEWER = {Eduardo\ Garc\'ia-R\'io},
       DOI = {10.1007/s12220-014-9471-8},
       URL = {https://doi.org/10.1007/s12220-014-9471-8},
}

@misc{naber2006some,
  title         = {Some geometry and analysis on {Ricci} solitons},
  author        = {Naber, Aaron},
  year          = {2006},
  eprint        = {math/0612532},
  archivePrefix = {arXiv},
  note          = {arXiv:math/0612532}
}

@incollection{CaoChenZhu2008,
  author    = {Cao, Huai-Dong and Chen, Bing-Long and Zhu, Xi-Ping},
  title     = {Recent developments on {Hamilton}'s {Ricci} flow},
  editor    = {Cao, Huai-Dong and Yau, Shing-Tung},
  booktitle = {Surveys in Differential Geometry. Vol. XII.
               Geometric Flows},
  series    = {Surv. Differ. Geom.},
  volume    = {12},
  pages     = {47--112},
  publisher = {International Press},
  address   = {Somerville, MA},
  year      = {2008},
  isbn      = {978-1-57146-118-6},
  doi       = {10.4310/SDG.2007.v12.n1.a3},
  url       = {https://doi.org/10.4310/SDG.2007.v12.n1.a3}
}

@article {GuZhu2008,
    AUTHOR = {Gu, Hui-Ling and Zhu, Xi-Ping},
     TITLE = {The existence of type {II} singularities for the {R}icci flow
              on {$S^{n+1}$}},
   JOURNAL = {Comm. Anal. Geom.},
  FJOURNAL = {Communications in Analysis and Geometry},
    VOLUME = {16},
      YEAR = {2008},
    NUMBER = {3},
     PAGES = {467--494},
      ISSN = {1019-8385,1944-9992},
   MRCLASS = {53C44},
  MRNUMBER = {2429966},
MRREVIEWER = {Weimin\ Sheng},
       DOI = {10.4310/cag.2008.v16.n3.a1},
       URL = {https://doi.org/10.4310/cag.2008.v16.n3.a1},
}

@article {Kotschwar2008,
    AUTHOR = {Kotschwar, Brett},
     TITLE = {On rotationally invariant shrinking {R}icci solitons},
   JOURNAL = {Pacific J. Math.},
  FJOURNAL = {Pacific Journal of Mathematics},
    VOLUME = {236},
      YEAR = {2008},
    NUMBER = {1},
     PAGES = {73--88},
      ISSN = {0030-8730,1945-5844},
   MRCLASS = {53C44},
  MRNUMBER = {2398988},
MRREVIEWER = {Esther\ Cabezas Rivas},
       DOI = {10.2140/pjm.2008.236.73},
       URL = {https://doi.org/10.2140/pjm.2008.236.73},
}

@misc{perelman2003ricci,
  title         = {{Ricci} flow with surgery on three-manifolds},
  author        = {Perelman, Grisha},
  year          = {2003},
  eprint        = {math/0303109},
  archivePrefix = {arXiv},
  note          = {arXiv:math/0303109}
}

@incollection{Hamilton1988the,
  author    = {Hamilton, Richard S.},
  title     = {The {Ricci} flow on surfaces},
  editor    = {Isenberg, James A.},
  booktitle = {Mathematics and General Relativity
               ({Santa Cruz}, {CA}, 1986)},
  series    = {Contemp. Math.},
  volume    = {71},
  pages     = {237--262},
  publisher = {American Mathematical Society},
  address   = {Providence, RI},
  year      = {1988},
  isbn      = {0-8218-5079-2},
  doi       = {10.1090/conm/071/954419},
  url       = {https://doi.org/10.1090/conm/071/954419}
}

@article {Ivey1993Ricci,
    AUTHOR = {Ivey, Thomas},
     TITLE = {Ricci solitons on compact three-manifolds},
   JOURNAL = {Differential Geom. Appl.},
  FJOURNAL = {Differential Geometry and its Applications},
    VOLUME = {3},
      YEAR = {1993},
    NUMBER = {4},
     PAGES = {301--307},
      ISSN = {0926-2245,1872-6984},
   MRCLASS = {53C21 (58G30)},
  MRNUMBER = {1249376},
MRREVIEWER = {Emmanuel\ Hebey},
       DOI = {10.1016/0926-2245(93)90008-O},
       URL = {https://doi.org/10.1016/0926-2245(93)90008-O},
}

@phdthesis{anselli2020phi,
  title={$\varphi$-curvatures, harmonic-{E}instein manifolds and {E}instein-type structures},
  author={Anselli, Andrea},
  school={Universit{\`a} degli Studi di Milano},
  year={2020},
}

@article {Fernandez2014note,
    AUTHOR = {Fern\'andez-L\'opez, Manuel and Garc\'ia-R\'io, Eduardo},
     TITLE = {A note on locally conformally flat gradient {R}icci solitons},
   JOURNAL = {Geom. Dedicata},
  FJOURNAL = {Geometriae Dedicata},
    VOLUME = {168},
      YEAR = {2014},
     PAGES = {1--7},
      ISSN = {0046-5755,1572-9168},
   MRCLASS = {53C25 (53C24)},
  MRNUMBER = {3158028},
MRREVIEWER = {Stuart\ James\ Hall},
       DOI = {10.1007/s10711-012-9815-0},
       URL = {https://doi.org/10.1007/s10711-012-9815-0},
}

@article {Guo-Philipowski-Thalmaier2015,
    AUTHOR = {Guo, Hong Xin and Philipowski, Robert and Thalmaier, Anton},
     TITLE = {On gradient solitons of the {R}icci-harmonic flow},
   JOURNAL = {Acta Math. Sin. (Engl. Ser.)},
  FJOURNAL = {Acta Mathematica Sinica (English Series)},
    VOLUME = {31},
      YEAR = {2015},
    NUMBER = {11},
     PAGES = {1798--1804},
      ISSN = {1439-8516,1439-7617},
   MRCLASS = {53C44 (53C43 58E20)},
  MRNUMBER = {3406677},
MRREVIEWER = {C\u at\u alin\ L.\ Gherghe},
       DOI = {10.1007/s10114-015-4446-7},
       URL = {https://doi.org/10.1007/s10114-015-4446-7},
}


\end{document}